\documentclass[11pt,a4paper]{article}
\usepackage[margin=28mm]{geometry}
\usepackage[T1]{fontenc}
\usepackage{lmodern} \usepackage{amsmath,amssymb,amsthm,mathtools} \usepackage{bm} \usepackage{microtype} \usepackage{needspace} \usepackage[colorlinks=true,linkcolor=blue,citecolor=blue,urlcolor=blue]{hyperref}
\newtheorem{theorem}{Theorem}
\newtheorem{remark}{Remark}
\newtheorem{conjecture}{Conjecture}
\newtheorem{lemma}[theorem]{Lemma}
\DeclareMathOperator{\tr}{tr} \DeclareMathOperator{\diag}{diag}
\newcommand{\eps}{\varepsilon}
\newcommand{\N}{\mathbb{N}} 

\newcommand{\Addresses}{{ \bigskip \footnotesize

Zhiqiang Xu, \textsc{State Key Laboratory of Mathematical Sciences, Academy of Mathematics and Systems Science, Chinese Academy of Sciences, Beijing 100190, China;    School of Mathematical Sciences, University of Chinese Academy of Sciences, Beijing 100049, China. } \par\nopagebreak \textit{E-mail address}: \texttt{xuzq@lsec.cc.ac.cn}

\medskip

Zili Xu, \textsc{School of Mathematical Sciences,  Key Laboratory of MEA (Ministry of Education), Shanghai Key Laboratory of PMMP, and Nantong Institute for Applied Mathematics and Artificial Intelligence, East China Normal University, Shanghai 200241, China}\par\nopagebreak \textit{E-mail address}: \texttt{zlxu@math.ecnu.edu.cn} }}

\begin{document}

\title{Counterexamples to a Conjecture of Marcus, Spielman, and Srivastava on Mixed Characteristic Polynomials}
\author{Zhiqiang Xu, Zili Xu} \date{}

\maketitle

\begin{abstract}
Marcus, Spielman, and Srivastava used mixed characteristic polynomials
to solve the Kadison--Singer problem. They conjectured that among families
of positive semidefinite matrices that sum to the identity and satisfy
a common trace bound, a prescribed scalar family maximizes the largest
root. We disprove this conjecture using generalized Laguerre polynomials.
For each positive integer \(k\), we construct real diagonal counterexamples
with trace bound \(2/(2k+1)\) in all sufficiently large odd dimensions.
These examples show that redistributing the diagonal entries can increase
the largest root of the mixed characteristic polynomial even when the
trace of each matrix is fixed.
\end{abstract}

\section{Introduction}\label{sec:intro}

\subsection{Problem setup}
For each $d\in\N$, let $\bm{I}_d$ denote the $d\times d$ identity matrix, where  $\N:=\{1,2,\ldots\}$.  Given $d,\ell\in\N$ and a family $\mathcal A=(\bm{A}_1,\ldots,\bm{A}_\ell)$ of positive semidefinite Hermitian $d\times d$ matrices, define its mixed characteristic polynomial by
\begin{equation}
  \label{eq:mcp}
  \mu_{\mathcal A}(x)= \left. \prod_{i=1}^{\ell}(1-\partial_{z_i}) \det\left(x\bm{I}_d+\sum_{i=1}^{\ell}z_i\bm{A}_i\right) \right|_{z_1=\cdots=z_\ell=0}.
\end{equation}

Here $\partial_{z_i}$ denotes differentiation in $z_i$. This polynomial is real-rooted \cite[Corollary~4.4]{MSS}; that is, it has only real zeros. Mixed characteristic polynomials are a central tool in the interlacing-families method \cite{MSSI,MSS}. Bounds on their largest roots were used to prove Weaver's $\mathrm{KS}_2$ conjecture \cite{Weaver} and obtain paving estimates, yielding a solution of the Kadison-Singer problem \cite{MSS}.

For $d\in\N$ and a real number $\eps>0$, define the matrix family $\mathcal P_{d,\eps}=(\bm{P}_1,\ldots,\bm{P}_{\lfloor \frac{d}{\eps}\rfloor+1})$, where
\begin{equation}
  \label{xueq21}
  \bm{P}_i=
  \begin{cases}
    \frac{\eps}{d}\cdot \bm{I}_d & \text{if $1\leq i\leq \lfloor \frac{d}{\eps}\rfloor$,}\\
    \bigl(1-\frac{\eps}{d}\lfloor \frac{d}{\eps}\rfloor\bigr)\cdot \bm{I}_d & \text{if $i=\lfloor \frac{d}{\eps}\rfloor+1$.}
  \end{cases}
\end{equation}
The last matrix may be omitted when it is zero. Marcus, Spielman and Srivastava conjectured that this scalar family maximizes the largest root of the mixed characteristic polynomial among positive semidefinite families with sum $\bm{I}_d$ and trace bound $\eps$ \cite[Section 7.2]{MSS}.  More specifically, for any $d\in\N$ and $\eps>0$ we define
\begin{equation*}
  \mathcal{A}({d,\eps}):=\{(\bm{A}_1,\ldots,\bm{A}_\ell): \ell\in\mathbb{N}, \  \sum_{i=1}^{\ell}\bm{A}_i=\bm{I}_d, \  \bm{A}_i\succeq \bm{0},\ \tr \bm{A}_i\le\eps,\ \forall 1\leq i\leq \ell  \}.
\end{equation*}
Here every $\bm A_i$ is a Hermitian $d\times d$ matrix, and $\bm A_i\succeq\bm0$ means that $\bm A_i$ is positive semidefinite.
By construction, $\mathcal P_{d,\eps}\in\mathcal A(d,\eps)$.
Their conjecture in \cite[Section 7.2]{MSS} can be stated as follows.

\begin{conjecture}
\label{conj1}
Let $d\in\N$ and $\eps>0$. For every matrix family
$\mathcal{A}\in\mathcal{A}(d,\eps)$, we have
\begin{equation}
  \label{eq:conjecture}
  \lambda_{\max}(\mu_{\mathcal{A}})
  \leq \lambda_{\max}(\mu_{\mathcal{P}_{d,\eps}}).
\end{equation}
Here $\lambda_{\max}(p)$ denotes the largest root of a nonconstant
real-rooted polynomial $p$, and the family $\mathcal{P}_{d,\eps}$
is defined in \eqref{xueq21}.
\end{conjecture}

\subsection{Our contribution}
The following theorem disproves Conjecture~\ref{conj1} by giving explicit counterexamples for arbitrarily small trace bounds.

\begin{theorem}
\label{thm:main}
Let $k\in\N$ and set $\eps=\frac{2}{2k+1}$. For each odd integer $d\ge3$,  define $\mathcal Q_{d,\eps}=(\bm{Q}_1,\ldots,\bm{Q}_{M+k+1})$, where $M=\frac{d-1}{\eps}\in\N$  and
\begin{equation*}
  \bm{Q}_i=
  \begin{cases}
    \diag(\frac{1}{M}\cdot \bm{I}_{d-1},0) & \text{if $1\leq i\leq M$,}\\
    \diag(\bm{0}_{d-1},\eps) & \text{if $M+1\leq i\leq M+k$,}\\
    \diag(\bm{0}_{d-1},\frac{\eps}{2}) & \text{if $i=M+k+1$.}
  \end{cases}
\end{equation*}
Here $\bm{0}_{d-1}$ is the $(d-1)\times(d-1)$ zero matrix, and $\diag$ forms the indicated block diagonal matrix. Then $\mathcal Q_{d,\eps}\in \mathcal{A}({d,\eps})$. For every sufficiently large odd integer $d$, we have
\begin{equation}
  \label{eq:main}
  \lambda_{\max}(\mu_{\mathcal Q_{d,\eps}})>\lambda_{\max}(\mu_{\mathcal P_{d,\eps}}),
\end{equation}
where $\mathcal P_{d,\eps}$ is defined in \eqref{xueq21}.
\end{theorem}

\begin{remark}
Let $\eps_k=2/(2k+1)$ for $k\in\N$. Since $\eps_k$ tends to $0$, every
interval $(0,\eps_0]$ with $\eps_0>0$ contains some $\eps_k$ for which
Theorem~\ref{thm:main} gives
\(
\lambda_{\max}(\mu_{\mathcal Q_{d,\eps_k}})
>
\lambda_{\max}(\mu_{\mathcal P_{d,\eps_k}})
\)
for all sufficiently large odd $d$.
For a fixed $\eps_0\notin\{\eps_k:k\in\N\}$, the theorem leaves open
whether \eqref{eq:conjecture} holds in every dimension at $\eps=\eps_0$.
\end{remark}

\begin{remark}
Recently, Song and Yue~\cite{SY} established  the optimal
universal constant in Weaver's two-partition formulation of the
Kadison--Singer problem. A key ingredient in their proof
is a sharp estimate for the largest root of a special class of
mixed characteristic polynomials arising from the two-partition
problem. Their work and ours address complementary aspects of
the same extremal problem. While their work focuses on the optimal
dimension-free constant, we investigate the extremal structure of
mixed characteristic polynomials for general positive semidefinite
matrices in a fixed dimension under a prescribed trace bound.
Our results show that although the scalar family proposed by
Marcus, Spielman, and Srivastava asymptotically attains their
dimension-free bound, it need not maximize the largest root
in finite dimensions.
\end{remark}

\section{Proof of Theorem~\ref{thm:main}}\label{sec:proof}

Adding a scalar matrix applies an operator of the form $1-s\partial_x$.
Lowering the degree of $x^d$ by one can be done by differentiation,
which commutes with all these operators. This is why we compare the
largest zero of $L_d^{(\alpha)}$ with those of $(1-r\partial_x)L_d^{(\alpha)}$ and $\partial_x L_d^{(\alpha)}$.

We use the normalization \cite[Eq.~18.5.12]{DLMF}
\[
 L_d^{(\alpha)}(x)=\sum_{j=0}^d\binom{d+\alpha}{d-j}\frac{(-x)^j}{j!},
 \qquad \alpha>-1 .
\]
Its zeros are positive and simple by orthogonality
\cite[Table~18.3.1 and \S18.2(vi)]{DLMF}. For $s>0$ and integers $t\ge d$,
the binomial theorem gives
\begin{equation}\label{eq:laguerre-main}
 (1-s\partial_x)^t x^d
 =\sum_{j=0}^d\binom tj(-s)^j\frac{d!}{(d-j)!}x^{d-j}
 =(-s)^d d!\,L_d^{(t-d)}\!\left(\frac{x}{s}\right).
\end{equation}
We shall also use the identities
\begin{equation}\label{eq:identities}
 (1-\partial_x)L_d^{(\alpha)}=L_d^{(\alpha+1)},\qquad
 \partial_x L_d^{(\alpha)}=-L_{d-1}^{(\alpha+1)}.
\end{equation}
The first identity follows by Pascal's rule applied to the coefficients.
The second follows by differentiation \cite[Eq.~18.9.23]{DLMF}.

To prove  Theorem~\ref{thm:main}, we also need the following lemma, whose proof is postponed to Section \ref{sec:laguerre}.

\begingroup
\setlength{\abovedisplayskip}{6pt plus 2pt minus 2pt}
\setlength{\belowdisplayskip}{6pt plus 2pt minus 2pt}
\setlength{\belowdisplayshortskip}{4pt plus 2pt minus 2pt}
\begin{lemma}\label{lem:shifts}
Fix $\theta\in(0,1)$. For each integer $d\ge2$, let $\alpha_d>-1$
and $0\le r_d\le1$. Suppose that $d+\alpha_d=\frac{d}{\theta}+O(1)$
as $d\to\infty$. Then
\begin{subequations}\label{eq:shifts}
\begin{align}
 \frac{\lambda_{\max}(L_d^{(\alpha_d)})}{d}
 &=\frac{(1+\sqrt\theta)^2}{\theta}+O(d^{-2/3}),\label{eq:edge}\\
 \lambda_{\max}\!\left((1-r_d\partial_x)L_d^{(\alpha_d)}\right)-\lambda_{\max}(L_d^{(\alpha_d)})
 &=\frac{r_d(1+\sqrt\theta)}{1+(1-r_d)\sqrt\theta}+O(d^{-2/3}),
 \label{eq:forward}\\
 \lambda_{\max}(L_d^{(\alpha_d)})-\lambda_{\max}(\partial_x L_d^{(\alpha_d)})
 &=\frac{1+\sqrt\theta}{\sqrt\theta}+O(d^{-2/3}).\label{eq:back}
\end{align}
\end{subequations}
The error in \eqref{eq:forward} is uniform for $0\le r_d\le1$.
\end{lemma}

Now we give a proof of Theorem~\ref{thm:main}.
\begin{proof}[Proof of Theorem~\ref{thm:main}]
Fix $\eps=\frac{2}{2k+1}$. For odd $d$ we have
$M=\frac{d-1}{\eps}=\frac{(d-1)(2k+1)}{2}\in\N$ and
$M+k=\frac{d}{\eps}-\frac12=\lfloor\frac{d}{\eps}\rfloor$.
By construction, each $\bm{Q}_i$ is positive semidefinite and
$\sum_{i=1}^{M+k+1}\bm{Q}_i=\bm{I}_d$.
Moreover, $\tr(\bm{Q}_i)=\eps$ for $1\le i\le M+k$, and
$\tr(\bm{Q}_{M+k+1})=\frac{\eps}{2}$.
Thus $\mathcal Q_{d,\eps}\in\mathcal A(d,\eps)$.

We next prove \eqref{eq:main}. In \eqref{eq:mcp}, a scalar matrix
$s\bm I_d$ contributes the factor $1-s\partial_x$. For $\mathcal Q_{d,\eps}$,
the two diagonal blocks involve disjoint sets of variables, and the last
coordinate contributes the factor $x-k\eps-\frac{\eps}{2}=x-1$. Thus
\begin{subequations}
\begin{align}
 \mu_{\mathcal P_{d,\eps}}(x)
 &=\left(1-\frac{\eps}{2d}\partial_x\right)
   \left(1-\frac{\eps}{d}\partial_x\right)^{\frac{d}{\eps}-\frac12}x^d,\label{eq-P}\\
 \mu_{\mathcal Q_{d,\eps}}(x)
 &=(x-1)\left(1-\frac{\eps}{d-1}\partial_x\right)^{\frac{d-1}{\eps}}x^{d-1}.\label{eq-Q}
\end{align}
\end{subequations}
Applying \eqref{eq:laguerre-main} to \eqref{eq-P} and \eqref{eq-Q}
and using the chain rule, we obtain
\begin{subequations}
\begin{align}
  \mu_{\mathcal P_{d,\eps}}(x) &=\left(-\frac{\eps}{d}\right)^d d!\, \cdot \left[\left(1-\frac{1}{2}\partial_x\right)L_d^{(\beta_{d})}\right]\!\left(\frac{dx}{\eps}\right),\label{eq-P1}\\
  \mu_{\mathcal Q_{d,\eps}}(x) &=(x-1)\left(-\frac{\eps}{d-1}\right)^{d-1} (d-1)!\, \cdot  L_{d-1}^{(\gamma_{d})}\!\left(\frac{(d-1)x}{\eps}\right)\label{eq-Q1},
\end{align}
\end{subequations}
where
\begin{equation*}
  \beta_{d}=\frac{d}{\eps}-d-\frac12,\qquad \gamma_{d}=\frac{d-1}{\eps}-(d-1).
\end{equation*}
It follows from \eqref{eq-P1} that
\begin{equation}
  \label{eq:scalar-root}
  \lambda_{\max}(\mu_{\mathcal P_{d,\eps}}) =\frac{\eps}{d}\cdot \lambda_{\max}\!\left((1-\frac{1}{2}\partial_x)L_d^{(\beta_{d})}\right).
\end{equation}
By \eqref{eq-Q}, the monic polynomial $\frac{\mu_{\mathcal Q_{d,\eps}}(x)}{x-1}$
has coefficient $-(d-1)$ at $x^{d-2}$. Its roots have mean $1$, so
its largest root is at least $1$. Thus \eqref{eq-Q1} gives
\begin{equation}
  \label{eq:blockroot} \lambda_{\max}(\mu_{\mathcal Q_{d,\eps}}) =\lambda_{\max}\!\left(\frac{\mu_{\mathcal Q_{d,\eps}}(x)}{x-1}\right) =\frac{\eps}{d-1}\lambda_{\max}\!\left(L_{d-1}^{(\gamma_{d})}\right).
\end{equation}

To compare the two largest roots, we multiply both by $\frac{d}{\eps}$
and subtract $\lambda_{\max}(\partial_x L_d^{(\beta_d)})$.
The following two limits hold without the restriction that $d$ be odd.
\begin{subequations}
\begin{align}
  T_1&:=\lim_{d\to\infty}\left[ \lambda_{\max}\!\left((1-\frac{1}{2}\partial_x)L_d^{(\beta_{d})}\right) -\lambda_{\max}(\partial_x L_d^{(\beta_{d})})\right] =\frac{2(1+\sqrt\eps)^2}{\sqrt\eps(2+\sqrt\eps)},\label{xueq4-2}\\
  T_2&:=\lim_{d\to\infty}\left[ \frac{d}{d-1}\lambda_{\max}\!\left(L_{d-1}^{(\gamma_{d})}\right) -\lambda_{\max}\!\left(\partial_x L_d^{(\beta_{d})}\right) \right] =\frac{(1+\sqrt\eps)(2+\sqrt\eps)}{2\sqrt\eps}.\label{xueq4-1}
\end{align}
\end{subequations}
Combining these two limits with \eqref{eq:scalar-root} and
\eqref{eq:blockroot} for odd $d$, we obtain
\begin{equation}\label{eq:root-comparison}
 \lim_{\substack{d\to\infty\\ d\ \mathrm{odd}}}
 d\left[\lambda_{\max}(\mu_{\mathcal Q_{d,\eps}})
 -\lambda_{\max}(\mu_{\mathcal P_{d,\eps}})\right]
 =\eps(T_2-T_1)=\frac{\eps\sqrt\eps(1+\sqrt\eps)}{2(2+\sqrt\eps)}>0.
\end{equation}
Here the limit is taken through odd $d$ because we require $d$ to be odd so that $M=\frac{d-1}{\eps}$ is an integer and the matrix family $\mathcal Q_{d,\eps}$ is well defined. 
Hence \eqref{eq:main} holds for every sufficiently large odd $d$.

It remains to prove \eqref{xueq4-2} and \eqref{xueq4-1}.
Since $d+\beta_d=\frac{d}{\eps}-\frac12$, applying \eqref{eq:forward}
with $r=\frac12$ and \eqref{eq:back} to $L_d^{(\beta_d)}$ gives
\[
 T_1=\frac{1+\sqrt\eps}{\sqrt\eps}+\frac{1+\sqrt\eps}{2+\sqrt\eps}
    =\frac{2(1+\sqrt\eps)^2}{\sqrt\eps(2+\sqrt\eps)}.
\]
We next prove \eqref{xueq4-1}. Since $\beta_d+1=\gamma_d+k$,
the Laguerre identities \eqref{eq:identities} give
\[
 \partial_x L_d^{(\beta_d)}=-L_{d-1}^{(\beta_d+1)}
 =-(1-\partial_x)^k L_{d-1}^{(\gamma_d)}.
\]
For $0\le j<k$, we have $(d-1)+\gamma_d+j=\frac{d-1}{\eps}+j$.
Applying \eqref{eq:forward} with $r=1$ to $L_{d-1}^{(\gamma_d+j)}$
and summing the $k$ differences, we obtain
\[
 \lambda_{\max}(L_{d-1}^{(\beta_d+1)})-\lambda_{\max}(L_{d-1}^{(\gamma_d)})
 =k(1+\sqrt\eps)+O(d^{-2/3}),
\]
since $k$ is fixed. Hence, by \eqref{eq:edge},
\begin{equation*}
 \begin{aligned}
  T_2&=\lim_{d\to\infty}\frac{\lambda_{\max}(L_{d-1}^{(\gamma_d)})}{d-1}
  +\lim_{d\to\infty}\left[\lambda_{\max}(L_{d-1}^{(\gamma_d)})
                          -\lambda_{\max}(L_{d-1}^{(\beta_d+1)})\right]\\
  &=\frac{(1+\sqrt\eps)^2}{\eps}-k(1+\sqrt\eps)
   =\frac{1+\sqrt\eps}{\sqrt\eps}+\frac{1+\sqrt\eps}{2}
   =\frac{(1+\sqrt\eps)(2+\sqrt\eps)}{2\sqrt\eps},
 \end{aligned}
\end{equation*}
where we used $\frac1\eps-k=\frac12$. This proves \eqref{xueq4-1}.
\end{proof}

\endgroup

\section{Estimate the largest roots of the generalized Laguerre polynomials}\label{sec:laguerre}

Here we give a proof of Lemma \ref{lem:shifts}.
\begin{proof}[ Proof of Lemma \ref{lem:shifts}]
For brevity, write $\alpha:=\alpha_d$ and $r:=r_d$.
Set $L(x):=L_d^{(\alpha)}(x)$ and $\lambda:=\lambda_{\max}(L)$.
Let $\xi_1<\cdots<\xi_{d-1}$ be the zeros of $L(x)$ below $\lambda$.
Here we suppress the dependence of $L(x),\lambda,\xi_j$ on $d$.

We first prove \eqref{eq:edge}. 
Note that $\alpha=d(\frac1\theta-1)+O(1)$, so
$\alpha>50$ for all sufficiently large $d$. Krasikov's estimate
\cite[Theorem~5(i), Eq.~(11)]{Krasikov} gives
\[
 \frac{\lambda}{(\sqrt{d+\alpha+1}+\sqrt d)^2}
 =1+O\!\left(d^{-1/6}(d+\alpha)^{-1/2}\right)=1+O(d^{-2/3}).
\]
Our assumption also gives
\[
 \frac{(\sqrt{d+\alpha+1}+\sqrt d)^2}{d}
 =\left(1+\sqrt{\frac{d+\alpha+1}{d}}\right)^2
 =\frac{(1+\sqrt\theta)^2}{\theta}+O(d^{-1}).
\]
Multiplying these two estimates proves \eqref{eq:edge}.

We next prove \eqref{eq:forward} and \eqref{eq:back}.
Denote
\[
 U=\sum_{j=1}^{d-1}\frac{1}{\lambda-\xi_j},\qquad
 V=\sum_{j=1}^{d-1}\frac{1}{(\lambda-\xi_j)^2}.
\]
We claim that
\begin{equation}\label{eq:UV}
 U=\frac{\sqrt\theta}{1+\sqrt\theta}+O(d^{-2/3}),\qquad
 V=O(d^{-2/3}).
\end{equation}
We shall prove this claim at the end. Assuming it for now, we establish
the estimates in the lemma.

To prove \eqref{eq:forward}, first suppose $0<r\le1$ and set
$t:=\lambda_{\max}(L-rL')-\lambda$.
The logarithmic derivative is
\[
 \frac{L'(x)}{L(x)}=\frac{1}{x-\lambda}
 +\sum_{j=1}^{d-1}\frac{1}{x-\xi_j}.
\]
It decreases strictly from $+\infty$ to $-\infty$ in every gap between
consecutive zeros of $L$, and from $+\infty$ to $0$ on
$(\lambda,\infty)$. Thus $\frac{L'}{L}=\frac1r$ has one solution in
each of the $d-1$ gaps and one above $\lambda$.
None of the zeros of $L$ is a zero of $L-rL'$, since they are simple.
The $d$ solutions just found are therefore all the zeros of $L-rL'$;
in particular, $t>0$. Evaluation at $\lambda+t$ gives
\[
 \frac1r=\frac1t+\sum_{j=1}^{d-1}\frac{1}{\lambda-\xi_j+t}.
\]
The sum on the right is at most $U$. By \eqref{eq:UV}, for all
sufficiently large $d$ and every $0\le r\le1$,
\[
 U\ge\frac{\sqrt\theta}{2(1+\sqrt\theta)}>0,\qquad
 1-rU\ge1-U\ge\frac{1}{2(1+\sqrt\theta)}>0.
\]
Consequently $\frac1t\ge\frac1r-U=\frac{1-rU}{r}$, and hence
$0<t\le\frac{r}{1-rU}$. Subtracting the sums term by term gives
\begin{equation*}
 0\le U-\frac1r+\frac1t
 =\sum_{j=1}^{d-1}
 \frac{t}{(\lambda-\xi_j)(\lambda-\xi_j+t)}\le tV.
\end{equation*}
Multiplication by $\frac{rt}{1-rU}$ now yields the explicit error bound
\begin{equation}\label{xueq1}
 0\le\frac{r}{1-rU}-t
 =\frac{rt}{1-rU}\left(U-\frac1r+\frac1t\right)
 \le\frac{rt^2V}{1-rU}
 \le\frac{r^3V}{(1-rU)^3}=O(d^{-2/3}).	
\end{equation}
The last error is uniform for $0<r\le1$, by the lower bound on
$1-rU$. Moreover,
\begin{equation}\label{xueq2}
 \frac{r}{1-rU}-\frac{r(1+\sqrt\theta)}{1+(1-r)\sqrt\theta}
 =\frac{r^2\left(U-\frac{\sqrt\theta}{1+\sqrt\theta}\right)}
 {(1-rU)\left(1-\frac{r\sqrt\theta}{1+\sqrt\theta}\right)}
 =O(d^{-2/3}),
\end{equation}
since both denominator factors have positive lower bounds independent
of $r$. Combining \eqref{xueq2} with \eqref{xueq1} proves \eqref{eq:forward} for $r>0$ with a
uniform error. For $r=0$, both the displacement and its stated main
term are zero, so \eqref{eq:forward} holds on the full interval.

For \eqref{eq:back}, set $s:=\lambda-\lambda_{\max}(L')$.
By Rolle's theorem and the degree of $L'$,
\[
 \xi_{d-1}<\lambda-s<\lambda,\qquad
 0<s<\lambda-\xi_{d-1}.
\]
In particular, $\lambda-\xi_j-s>0$ for every $j<d$ and
$L(\lambda-s)\ne0$. Since $L'(\lambda-s)=0$, evaluation of the
logarithmic derivative at $\lambda-s$ gives
\[
 \frac1s=\sum_{j=1}^{d-1}\frac{1}{\lambda-\xi_j-s}\ge U,
 \qquad 0<s\le\frac1U.
\]
Every term $\frac{1}{(\lambda-\xi_j)^2}$ is at most $V$. Therefore
\[
 \frac{s}{\lambda-\xi_j}\le s\sqrt V\le\frac{\sqrt V}{U}.
\]
By \eqref{eq:UV}, the last expression is at most $\frac12$ once
$d$ is large. It follows that
$\lambda-\xi_j-s\ge\frac12(\lambda-\xi_j)$, and hence
\[
 0\le\frac1s-U
 =\sum_{j=1}^{d-1}
 \frac{s}{(\lambda-\xi_j)(\lambda-\xi_j-s)}
 \le2sV.
\]
Multiplying by $\frac{s}{U}$ and then using $s\le\frac1U$ gives
\[
 0\le\frac1U-s
 =\frac{s}{U}\left(\frac1s-U\right)
 \le\frac{2s^2V}{U}\le\frac{2V}{U^3}=O(d^{-2/3}).
\]
Finally, \eqref{eq:UV} and the positive lower bound on $U$ imply
\[
 \frac1U-\frac{1+\sqrt\theta}{\sqrt\theta}
 =\frac{\frac{\sqrt\theta}{1+\sqrt\theta}-U}
 {U\frac{\sqrt\theta}{1+\sqrt\theta}}
 =O(d^{-2/3}).
\]
Together, the last two estimates prove \eqref{eq:back}.

It remains to prove \eqref{eq:UV}. Write $L(x)=(x-\lambda)R(x)$.
Since $\frac{R'(x)}{R(x)}=\sum_{j=1}^{d-1}\frac{1}{x-\xi_j}$, we have
$\frac{R'(\lambda)}{R(\lambda)}=U$ and
$\bigl(\frac{R'}{R}\bigr)'(\lambda)=-V$. Thus
\[
 \frac{L''(\lambda)}{L'(\lambda)}=2\frac{R'(\lambda)}{R(\lambda)}=2U,
 \qquad
 \frac{L'''(\lambda)}{L'(\lambda)}=3\frac{R''(\lambda)}{R(\lambda)}
 =3(U^2-V).
\]
Evaluating the Laguerre equation $xL''+(\alpha+1-x)L'+dL=0$
\cite[Table~18.8.1]{DLMF} and its derivative at $\lambda$ and
dividing by $L'(\lambda)\ne0$ gives
\[
 2\lambda U=\lambda-\alpha-1,\qquad
 3\lambda(U^2-V)+2(\alpha+2-\lambda)U+d-1=0.
\]
Substituting $\alpha+2-\lambda=1-2\lambda U$ into the second identity
yields $3V=\frac{d-1+2U}{\lambda}-U^2$.
By \eqref{eq:edge}, $\frac{d}{\lambda}
=\frac{\theta}{(1+\sqrt\theta)^2}+O(d^{-2/3})$.
Since $\frac{\alpha+1}{d}=\frac{1-\theta}{\theta}+O(d^{-1})$, we obtain
\[
 U=\frac12\left(1-\frac{\alpha+1}{d}\frac{d}{\lambda}\right)
 =\frac12\left(1-\frac{1-\theta}{(1+\sqrt\theta)^2}\right)+O(d^{-2/3})
 =\frac{\sqrt\theta}{1+\sqrt\theta}+O(d^{-2/3}).
\]
Thus $\frac{d}{\lambda}$ and $U^2$ have the same leading term
$\frac{\theta}{(1+\sqrt\theta)^2}$. Since $U$ is bounded, it follows that
\[
 3V=\left(\frac{d}{\lambda}-U^2\right)+\frac{2U-1}{\lambda}
 =O(d^{-2/3})+O(d^{-1})=O(d^{-2/3}).
\]
This proves \eqref{eq:UV}.
\end{proof}

{\bf Use of Artificial Intelligence.} This work was developed with the assistance of large language models (ChatGPT 6.2) through iterative interactions with the authors. These interactions contributed to the conception and refinement of the counterexample construction,  the development and verification of the mathematical proofs, and the preparation and revision of the manuscript. The authors independently reviewed and critically evaluated all AI-assisted contributions, verified the mathematical arguments, and revised the manuscript as necessary. The authors take full responsibility for the mathematical correctness, originality, and overall content of this work.

\Addresses


\begin{thebibliography}{99}
\bibitem{MSS} A.~W. Marcus, D.~A. Spielman and N. Srivastava, \emph{Interlacing families II: Mixed characteristic polynomials and the Kadison-Singer problem}, Annals of Mathematics \textbf{182} (2015), no.~1, 327-350.

\bibitem{MSSI} A.~W. Marcus, D.~A. Spielman and N. Srivastava, \emph{Interlacing families I: Bipartite Ramanujan graphs of all degrees}, Annals of Mathematics \textbf{182} (2015), no.~1, 307-325.

\bibitem{Weaver} N.~Weaver, \emph{The Kadison-Singer problem in discrepancy theory}, Discrete Mathematics \textbf{278} (2004), nos.~1-3, 227-239.

\bibitem{DLMF} \emph{NIST Digital Library of Mathematical Functions}, {Chapter~18, Orthogonal Polynomials}. See \S18.2(vi), Tables~18.3.1 and 18.8.1, and Eqs.~18.5.12 and 18.9.23.

\bibitem{SY}
Z.~Song and S.~Yue,
\emph{The optimal constant for the Kadison--Singer problem},
arXiv:2612.14795 (2026).

\bibitem{Krasikov} I. Krasikov, \emph{On extreme zeros of classical orthogonal polynomials}, J. Comput. Appl. Math. \textbf{193} (2006), no.~1, {168--182}. See also {arXiv:math/0306286}.

\end{thebibliography}
\end{document}